\documentclass[preprint,12pt]{elsarticle}

\usepackage{amsmath,amssymb,amsthm,mathtools}
\usepackage[margin=1.1in]{geometry}
\usepackage{booktabs,tikz}
\usepackage[hidelinks]{hyperref}

\newtheorem{theorem}{Theorem}[section]
\newtheorem{lemma}[theorem]{Lemma}
\newtheorem{proposition}[theorem]{Proposition}
\newtheorem{corollary}[theorem]{Corollary}
\theoremstyle{definition}
\newtheorem{definition}[theorem]{Definition}
\newtheorem{example}[theorem]{Example}
\theoremstyle{remark}
\newtheorem{remark}[theorem]{Remark}

\numberwithin{equation}{section}

\newcommand{\Z}{\mathbb{Z}}
\newcommand{\Zm}[1]{\Z/#1\Z}
\newcommand{\cl}[1]{\overline{#1}}
\newcommand{\lb}[1]{\mathsf{#1}}
\newcommand{\Sa}{\mathcal{S}_1}
\newcommand{\Sb}{\mathcal{S}_2}

\begin{document}
\begin{frontmatter}

\title{Shifted Schur equations: Off-diagonal Rado numbers and systems with a shared variable}
\author[1]{Yash Bakshi\corref{cor1}}
\ead{yashbakshi@iisc.ac.in}
\author[1]{L. Sunil Chandran}
\ead{sunil@iisc.ac.in}
\author[1]{Saraswati Girish Nanoti}
\ead{saraswatig@iisc.ac.in}
\cortext[cor1]{Corresponding author}
\address[1]{Department of Computer Science and Automation, Indian Institute of Science, Bangalore, India}

\begin{abstract}
We study two problems for the shifted Schur equation $x+y+c=z$.
In the first, we extend our previous work on the two-color case~\cite{ABCN}
to $r\ge 3$ colors. Given an $r$-tuple of integer shifts
$(c_1,\ldots,c_r)$, we assign one equation to each color: color $i$
is assigned $x+y+c_i=z$ for $1\le i\le r$. We prove that the
off-diagonal Rado number is finite if and only if $c_1=\cdots=c_r$.
When the shifts have a common value $c$, this number is the ordinary
$r$-color Rado number of $x+y+c=z$. 
In the second problem, we resolve the two conjectures of Vestal and Glackin~\cite{vestal2025linear} concerning two shifted Schur equations that share either their sum or a common variable. For integer shifts $-1\le c\le k$, both Rado numbers equal $4k+5$ when the shifts have the same parity and are infinite otherwise.
\end{abstract}

\end{frontmatter}
\section{Introduction}\label{sec:intro}
For a positive integer $N$, write $[N]=\{1,2,\dots,N\}$.
Schur's theorem~\cite{Schur} states that for every positive integer
$r$, there exists an $N$ such that every $r$-coloring of $[N]$ contains
a monochromatic solution of $x+y=z$. The Schur number $S(r)$ is the
largest $N$ for which some $r$-coloring of $[N]$ avoids such a solution.
It is known that $S(3)=13$~\cite{heule2018schur}.
A natural inhomogeneous variant is the shifted Schur equation
\begin{equation}\label{eq:shifted}
  x+y+c=z.
\end{equation}
Its $r$-color Rado number is the least $N$ such that every $r$-coloring
of $[N]$ contains a monochromatic solution of \eqref{eq:shifted}.
Burr and Loo~\cite{BurrLoo1975} determined the two-color Rado number is $4c+5$ for every integer $c\ge 0$. Its proof appears
in~\cite[Theorem~2.2]{vestal2025linear}. Schaal~\cite{Schaal}
proved the three-color Rado number is $13c+14$ for every
integer $c\ge 0$ (see also~\cite{ahmed2025symbolic}).
For pairs of Schur-type equations, in our previous work~\cite{ABCN}, we determined the
two-color off-diagonal Rado numbers, and a related variant~\cite{adak2027off}. Johnson and Schaal~\cite{johnson2005disjunctive} and  Sabo et al.~\cite{sabo2007disjunctive} studied the disjunctive variant, in
which a monochromatic solution of any one of the equations suffices. Vestal and Glackin~\cite{vestal2025linear} determined the two-color
Rado number for a system of two shifted Schur equations in disjoint
variables, requiring both equations to be satisfied simultaneously
within a single color class.

We pursue two directions suggested by these results. First, we extend
the off-diagonal problem to $r\ge 3$ colors and show that, for
arbitrary integer shifts, the Rado number is finite if and only if
all the shifts are equal. Second, we consider simultaneous solutions
when the equations share a variable. We determine the two-color Rado
numbers for systems with a common sum or a common variable, resolving
both conjectures of Vestal and Glackin~\cite{vestal2025linear}.

\subsection{Three colors with one equation per color}
Fix integers $c_1,c_2,c_3$ and, for $i\in\{1,2,3\}$, let $E_i$ denote the equation $x+y+c_i=z$.

\begin{definition}\label{def:T3}
Let $X$ be a set of positive integers, and let $\chi\colon X\to\{1,2,3\}$. An \emph{assigned monochromatic solution} for $\chi$ is a triple $(x,y,z)\in X^3$ together with an index $i\in\{1,2,3\}$ such that
$$
  x+y+c_i=z \qquad\text{and}\qquad \chi(x)=\chi(y)=\chi(z)=i .
$$
We say that $\chi$ is an \emph{avoiding coloring} if, for each
$i\in\{1,2,3\}$, the color class $\chi^{-1}(i)$ contains no
solution of $E_i$. Let $T_3(c_1,c_2,c_3)$ denote the least positive
integer $N$ for which there exists no avoiding coloring of $[N]$.
If no such $N$ exists, we set $T_3(c_1,c_2,c_3)=\infty$.
\end{definition}
When $c_1 = c_2 = c_3 = c$, the number $T_3(c,c,c)$ is the classical three-color
Rado number of \eqref{eq:shifted}. In previous work \cite{ABCN}, we determined the
exact values of the two-color off-diagonal Rado numbers for the shifted Schur equations
$x + y + c = z$ and $x + y + k = z$, where $c$ and $k$ are nonnegative integers.
Our first main result extends the off-diagonal problem to three colors. We show that $T_3(c_1,c_2,c_3)$ is infinite whenever the
shifts are not all equal.
\begin{theorem}\label{thm:A}
Let $c_1,c_2,c_3\in\mathbb{Z}$. Then $T_3(c_1,c_2,c_3)$ is finite
if and only if $c_1=c_2=c_3$. For a common shift $c$, we have
$$
T_3(c,c,c)=
\begin{cases}
13c+14, & c\ge 0,\\
\lfloor -13c/14\rfloor+1, & c<0.
\end{cases}
$$
\end{theorem}
For $c<0$, put $m=-c$. Then $m\ge 1$, and the equation
$x+y+c=z$ is equivalent to $x+y-z=m$.
By~\cite[Corollary~3.2]{thanatipanonda2020rado}, we have
$$
  T_3(c,c,c)
  = m-\left\lceil\frac{m}{14}\right\rceil+1
  = \left\lfloor\frac{-13c}{14}\right\rfloor+1.
$$
For $c\ge 0$, the exact value follows from Schaal's
theorem~\cite{Schaal}. For completeness, we include a short
derivation based on the classical result $S(3)=13$. The substance of Theorem~\ref{thm:A} is the construction for unequal shifts. For unequal shifts we construct an explicit periodic coloring of the positive integers with no assigned monochromatic solution. One such period is $2^{\nu_2(g)+1}$, where $g=\gcd(|c_2-c_1|,|c_3-c_1|)$ and $\nu_2(g)$ is the exponent of $2$ in $g$. The construction rests on a partition of the cyclic group $\Zm{2q}$ into three sets which become sum-free after suitable translations.

\subsection{Two colors and two equations with a common variable}

Vestal and Glackin \cite{vestal2025linear} studied the system
$$
  x_1+x_2+c=x_0,\qquad y_1+y_2+k=y_0
$$
in disjoint variables. They proved that for integers $-1\le c\le k$ its two-color Rado number is $4k+5$ when $c\equiv k\pmod 2$ and infinite otherwise \cite[Theorem~2.1]{vestal2025linear}. They then asked what happens when the two equations share a variable, and stated two conjectures \cite[Conjectures~4.1 and~4.2]{vestal2025linear} for the systems
\begin{align}
  \Sa &:\qquad x_1+x_2+c=z,\qquad y_1+y_2+k=z, \label{eq:S1}\\
  \Sb &:\qquad x_1+z+c=x_0,\qquad y_1+z+k=y_0. \label{eq:S2}
\end{align}
In $\Sa$ the two equations have a common sum, and in $\Sb$ a common addend. For a system $\mathcal{S}$, let $R_2(\mathcal{S})$ be the least $N$ such that every red-blue coloring of $[N]$ contains a solution of $\mathcal{S}$ in $[N]$ whose variables all have the same color. Variables may take equal values. If no such $N$ exists, then $R_2(\mathcal{S})=\infty$.

\begin{theorem}\label{thm:B}
Let $c$ and $k$ be integers with $-1\le c\le k$. Then
$$
  R_2(\Sa)=R_2(\Sb)=
  \begin{cases}
    4k+5 & \text{if } c\equiv k \pmod 2,\\[2pt]
    \infty & \text{otherwise.}
  \end{cases}
$$
\end{theorem}

This confirms both conjectures of Vestal and Glackin. The case of opposite parity follows from a parity coloring. For equal parity, the lower bound comes from the Burr--Loo coloring for the single equation $x+y+k=z$. The main challenge is to establish the corresponding upper bound. After the substitution $V=v+c$, both systems are
considered on the interval $[\gamma,8\delta+5\gamma]$,
where $\gamma=c+1$ and $\delta=(k-c)/2$.
For each system, we give a forcing argument using
the points $a\delta+b\gamma$ indexed by the $45$
integer pairs $(a,b)$ with $0\le a\le 8$ and
$1\le b\le 5$. The argument is independent of the
values of $\gamma$ and $\delta$.

\subsection{Organisation}

Section~\ref{sec:notation} fixes the notation used throughout. Part~I (Sections~\ref{sec:prelimA}--\ref{sec:more}) proves Theorem~\ref{thm:A} and Part~II (Sections~\ref{sec:lowerB}--\ref{sec:certificates}) proves Theorem~\ref{thm:B}. The two parts are independent and may be read in either order.

\section{Notation}\label{sec:notation}

We write $\Z_{>0}$ for the set of positive integers. An $r$-coloring of a set $X$ is any map from $X$ to a set of $r$ colors, and it need not use every color. In all systems considered here, variables may take equal values. A solution is \emph{monochromatic} if all of its variables receive the same color. For integers $u\le v$ we write $[u,v]$ for $\{n\in\Z : u\le n\le v\}$. For a positive integer $g$, $\nu_2(g)$ denotes the largest $e\ge 0$ such that $2^e$ divides $g$.

\section*{Part I. Off-diagonal Rado numbers}
\section{Preliminaries for Part I}\label{sec:prelimA}
For $m\ge 1$, we write $\Zm{m}$ for the integers modulo $m$ and $\cl{n}$ for the class of $n\in\Z$. When a subset of $\Zm{m}$ is described by inequalities, the inequalities refer to the representatives $0,1,\dots,m-1$. For $S,T\subseteq\Zm{m}$ and $t\in\Zm{m}$ we put $S+T=\{s+t' : s\in S,\ t'\in T\}$ and $S+t=\{s+t : s\in S\}$. A subset $S$ of an abelian group is \emph{sum-free} if $(S+S)\cap S=\emptyset$, that is, if there are no $u,v,w\in S$, not necessarily distinct, with $u+v=w$.

To prove that $T_3(c_1,c_2,c_3)=\infty$, it suffices to construct
a coloring $\chi\colon\Z_{>0}\to\{1,2,3\}$ that avoids
$(c_1,c_2,c_3)$, since its restriction to $[N]$ is an avoiding
coloring for every positive integer $N$.

For each integer $h\ge 1$, define the \emph{middle third} of
$\Zm{h}$ by
$$
  I_h=\left\{\bar{u}\in\Zm{h} :
  u\in\Z,\ \frac{h}{3}<u<\frac{2h}{3}\right\}.
$$

\begin{lemma}\label{lem:middle}
For every integer$h\ge 1$, the set $I_h$ is sum-free in $\Zm{h}$.
\end{lemma}

\begin{proof}
Let $u,v\in I_h$, viewed as integers in $(h/3,2h/3)$. Then, $2h/3<u+v<4h/3$. If $u+v<h$, the representative of $\cl{u+v}$ is $u+v$, which lies in $(2h/3,h)$. If $u+v\ge h$, the representative is $u+v-h$, which lies in $[0,h/3)$. In both cases $\cl{u+v}\notin I_h$.
\end{proof}

\begin{lemma}\label{lem:translate}
Let $S\subseteq\Zm{m}$ and $d\in\Zm{m}$. If $S+d$ is sum-free, then there are no $u,v,w\in S$ with $u+v+d=w$.
\end{lemma}

\begin{proof}
If $u,v,w\in S$ satisfy $u+v+d=w$, then $(u+d)+(v+d)=w+d$, and the three elements $u+d$, $v+d$, $w+d$ lie in $S+d$. This contradicts the hypothesis.
\end{proof}

\begin{lemma}\label{lem:pullback}
Let $\varphi\colon G\to H$ be a homomorphism of abelian groups and let $S\subseteq H$ be sum-free. Then $\varphi^{-1}(S)$ is sum-free in $G$.
\end{lemma}

\begin{proof}
If $u,v,w\in\varphi^{-1}(S)$ and $u+v=w$, then $\varphi(u)+\varphi(v)=\varphi(w)$ with all three terms in $S$, which is impossible.
\end{proof}

\section{A cyclic partition lemma}\label{sec:partition}

\begin{lemma}\label{lem:partition}
Let $q$ be a positive integer with $3\nmid q$, put $m=2q$, and let $\pi\colon\Zm{m}\to\Zm{q}$ be the reduction modulo $q$. Define
$$
  A=I_m,\qquad B=A+\cl{q},\qquad C=\pi^{-1}(I_q).
$$
Then the following hold.
\begin{enumerate}
  \item[(i)] $\Zm{m}$ is the disjoint union of $A$, $B$ and $C$.
  \item[(ii)] The sets $A$, $B+\cl{q}$ and $C+\cl{q}$ are sum-free.
\end{enumerate}
\end{lemma}

\begin{proof}
(i) By definition, $A=\{u : 2q/3<u<4q/3\}$. If $2q/3<u<q$ then $u+q$ lies in $(5q/3,2q)$, and if $q\le u<4q/3$ then $u+q-2q=u-q$ lies in $[0,q/3)$. Therefore
$$
  B=\{u : 0\le u<q/3\}\cup\{u : 5q/3<u<2q\}.
$$
For $0\le u<2q$ the representative of $\pi(u)$ is $u$ if $u<q$ and $u-q$ if $u\ge q$. Hence
$$
  C=\{u : q/3<u<2q/3\}\cup\{u : 4q/3<u<5q/3\}.
$$
\begin{figure}[htbp]
\centering
\begin{tikzpicture}[x=0.14\linewidth, y=1cm]
  \draw[thick] (0,0) -- (6,0);

  \foreach \x/\endpoint in {
    0/0, 1/{q/3}, 2/{2q/3}, 4/{4q/3}, 5/{5q/3}, 6/{2q}
  } {
    \node[below=5pt] at (\x,0) {$\endpoint$};
  }

  \foreach \x/\class in {0.5/B, 1.5/C, 3/A, 4.5/C, 5.5/B} {
    \node[above=4pt] at (\x,0) {$\class$};
  }

  \fill (0,0) circle[radius=1.8pt];
  \foreach \x in {1,2,4,5,6} {
    \draw[fill=white] (\x,0) circle[radius=1.8pt];
  }
\end{tikzpicture}
\caption{The partition of $\mathbb{Z}/2q\mathbb{Z}$ into
$A$, $B$, and $C$ in Lemma~\ref{lem:partition}.
Since $3\nmid q$, none of the four internal division points
is an integer.}
\label{fig:interval-partition}
\end{figure}
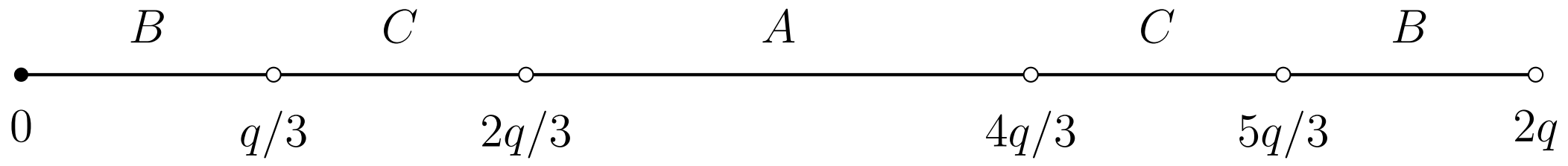
$$
  [0,q/3),\quad (q/3,2q/3),\quad (2q/3,4q/3),\quad (4q/3,5q/3),\quad (5q/3,2q)
$$
The five real intervals are pairwise disjoint, and their union is $[0,2q)$ with the four points $q/3$, $2q/3$, $4q/3$, $5q/3$ removed (circled in Figure~\ref{fig:interval-partition}). Since $3\nmid q$ and $\gcd(t,3)=1$ for $t\in\{1,2,4,5\}$, none of these four points is an integer. Thus every $u\in\{0,1,\dots,2q-1\}$ lies in exactly one of $A$, $B$ and $C$.

(ii) The set $A=I_m$ is sum-free by Lemma~\ref{lem:middle}. Next, $B+\cl{q}=A+\cl{2q}=A$ in $\Zm{m}$, so $B+\cl{q}$ is sum-free. Finally, $I_q$ is sum-free in $\Zm{q}$ by Lemma~\ref{lem:middle}, and $\pi$ is a homomorphism, so $C$ is sum-free by Lemma~\ref{lem:pullback}. Since $\pi(u+\cl{q})=\pi(u)$ for every $u$, membership in $C$ is unchanged by adding $\cl{q}$, and so $C+\cl{q}=C$ is sum-free.
\end{proof}

\begin{figure}[htbp]
\centering
\begin{tikzpicture}[font=\small]
  \draw[gray] (0,0) circle (1.4);
  \draw[dashed,gray] (0:1.4) -- (180:1.4);
  \foreach \i/\class in {0/B,1/B,2/C,3/A,4/A,5/A,6/C,7/B}{
    \pgfmathsetmacro{\ang}{90-45*\i}
    \fill (\ang:1.4) circle (1.6pt);
    \node at (\ang:1.9) {$\i_{\class}$};
  }
\end{tikzpicture}
\caption{The partition of $\mathbb Z/8\mathbb Z$.
The subscript gives the class of each residue. Adding $4$ takes each point to its antipode, interchanges $A$ and $B$, and exchanges the two elements of $C$ on the dashed diameter.}
\label{fig:circle}
\end{figure}
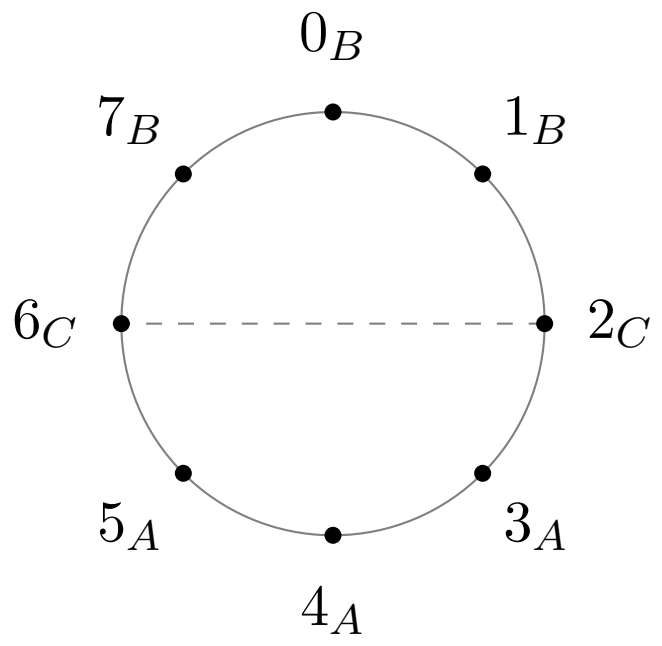

\begin{example}\label{ex:q4}
For $q=4$ and $m=8$, we get $I_8=\{3,4,5\}$ and $I_4=\{2\}$, hence $A=\{3,4,5\}$, $B=\{7,0,1\}$ and $C=\{2,6\}$. Figure~\ref{fig:circle} shows the half-turn in this example. For $q=1$, we get $A=\{1\}$, $B=\{0\}$ and $C=\emptyset$, because $I_1$ is empty.
\end{example}

\section{Unequal shifts}\label{sec:unequal}

To apply Lemma~\ref{lem:partition}, we seek a modulus under
which one shift differs from the other two by a half-turn.
Suppose that $c_1,c_2,c_3$ are not all equal, and let $q$ be
the largest power of $2$ dividing all pairwise differences
of the shifts. Modulo $2q$, the three shifts occupy exactly
two residue classes, which differ by $q$. Thus, one shift
is antipodal to the other two, as required.

\begin{lemma}\label{lem:normal}
Let $c_1,c_2,c_3$ be integers, not all equal. Put
$$
  g=\gcd\bigl(|c_2-c_1|,\,|c_3-c_1|\bigr),\qquad q=2^{\nu_2(g)},\qquad m=2q .
$$
Then there is a permutation $(\ell,j,j')$ of $(1,2,3)$ such that
\begin{equation}\label{eq:normal}
  c_j\equiv c_{j'}\equiv c_\ell+q \pmod{m}.
\end{equation}
\end{lemma}

\begin{proof}
Since the shifts are not all equal, $g>0$. As $q$ divides $g$, it divides $c_2-c_1$ and $c_3-c_1$, so the three shifts are congruent modulo $q$. The residues modulo $2q$ lying above a fixed residue modulo $q$ are exactly two, and they differ by $q$. Hence each $c_i$ is congruent modulo $m$ to $c_1$ or to $c_1+q$. If all three were congruent to $c_1$ modulo $m$, then $m=2^{\nu_2(g)+1}$ would divide both $c_2-c_1$ and $c_3-c_1$, hence divide $g$, contradicting the definition of $\nu_2(g)$. So both residue classes occur among the three shifts. One of the two classes therefore contains exactly one shift. Call its index $\ell$ and let $j,j'$ be the other two indices. Then $c_j\equiv c_{j'}\pmod m$, and $c_j-c_\ell$ is divisible by $q$ but not by $2q$, which gives $c_j-c_\ell\equiv q\pmod m$.
\end{proof}

\begin{proposition}\label{prop:unequal}
Let $c_1,c_2,c_3$ be integers, not all equal. Then $T_3(c_1,c_2,c_3)=\infty$.
\end{proposition}

\begin{proof}
Let $g$, $q$, $m$ and $(\ell,j,j')$ be as in Lemma~\ref{lem:normal}, and put $a=c_\ell$. Since $q$ is a power of $2$, we have $3\nmid q$, so Lemma~\ref{lem:partition} provides the partition $\Zm{m}=A\sqcup B\sqcup C$. Define $\chi\colon\Z_{>0}\to\{1,2,3\}$ by
$$
  \chi(n)=
  \begin{cases}
    \ell & \text{if } \cl{n+a}\in A,\\
    j    & \text{if } \cl{n+a}\in B,\\
    j'   & \text{if } \cl{n+a}\in C.
  \end{cases}
$$
This is well defined by Lemma~\ref{lem:partition}(i), and it is periodic with period $m$.

Suppose that $x,y,z\in\Z_{>0}$ and $i\in\{1,2,3\}$ satisfy $x+y+c_i=z$ and $\chi(x)=\chi(y)=\chi(z)=i$. Put $u=\cl{x+a}$, $v=\cl{y+a}$ and $w=\cl{z+a}$. Reducing the identity $(x+a)+(y+a)+(c_i-a)=z+a$ modulo $m$ gives
\begin{equation}\label{eq:reduced}
  u+v+\cl{c_i-a}=w .
\end{equation}
If $i=\ell$, then $c_i-a=0$ and $u,v,w\in A$, so \eqref{eq:reduced} reads $u+v=w$ with all three terms in $A$. This contradicts the fact that $A$ is sum-free. If $i=j$, then $u,v,w\in B$ and $c_i-a\equiv q\pmod m$ by \eqref{eq:normal}, so $u+v+\cl{q}=w$. Since $B+\cl{q}$ is sum-free by Lemma~\ref{lem:partition}(ii), Lemma~\ref{lem:translate} rules this out. If $i=j'$, the same argument applies with $C$ in place of $B$.
Hence $\chi$ avoids $(c_1,c_2,c_3)$, and so does its restriction
to $[N]$ for every positive integer $N$. Therefore,
$T_3(c_1,c_2,c_3)=\infty$.
\end{proof}

\begin{example}\label{ex:51729}
Take $(c_1,c_2,c_3)=(5,17,29)$. Then $g=\gcd(12,24)=12$, $q=4$ and $m=8$. The shifts are congruent to $5,1,5$ modulo $8$, so $\ell=2$, $\{j,j'\}=\{1,3\}$ and $a=17$. With the sets of Example~\ref{ex:q4} and $n+17\equiv n+1\pmod 8$, the coloring of Proposition~\ref{prop:unequal} is
$$
  \chi(n)=
  \begin{cases}
    1 & \text{if } n\equiv 0,6,7 \pmod 8,\\
    2 & \text{if } n\equiv 2,3,4 \pmod 8,\\
    3 & \text{if } n\equiv 1,5 \pmod 8.
  \end{cases}
$$
One can also check this directly. For color $1$, the residues of $x+y+5$ with $x,y\equiv 0,6,7$ lie in $\{1,2,3,4,5\}$. For color $2$, the residues of $x+y+17$ with $x,y\equiv 2,3,4$ lie in $\{5,6,7,0,1\}$. For color $3$, the residues of $x+y+29$ with $x,y\equiv 1,5$ lie in $\{3,7\}$. In each case the residue of $z$ falls outside the color class.
\end{example}

\begin{remark}\label{rem:unequal}
The period and the number of colors used have the following properties.
\begin{enumerate}
  \item[(a)] The period $m=2^{\nu_2(g)+1}$ is at most $2g$. It is an explicit witness and need not be the smallest period of an avoiding coloring.
  \item[(b)] Proposition~\ref{prop:unequal} uses only that the shifts are integers. The hypothesis $c\ge0$ enters the stated diagonal formula. For example, when $c=-1$, the triple $(1,1,1)$ is already a solution.
  \item[(c)] If $q=1$ then $C=\emptyset$ and color $j'$ is not used. If one insists that all three colors appear, recolor by $j'$ any nonempty proper subset of $\{n : \cl{n+a}\in B\}$. The classes of colors $j$ and $j'$ then both lie in the preimage of $B$, and both equations $E_j$ and $E_{j'}$ have normalized shift $q$ by \eqref{eq:normal}. The argument for the case $i=j$ in the proof of Proposition~\ref{prop:unequal} applies verbatim to each of them.
  \item[(d)] For $q\ge2$, the power of two $q$ is even, and $q\in A$, $0\in B$, $q/2\in C$, so the coloring uses all three colors.
\end{enumerate}
\end{remark}

\section{The diagonal case}\label{sec:diagonal}

In this section, all three equations coincide with $x+y+c=z$, so an assigned monochromatic solution is simply a monochromatic solution of this equation. We first show how solutions of $x+y=z$ transfer to the shifted equation.

\begin{lemma}\label{lem:dilation}
Let $r\ge 1$, $c\ge 0$ and $M\ge 1$ be integers such that every $r$-coloring of $[M]$ contains a monochromatic solution of $x+y=z$. Then every $r$-coloring of $[(c+1)M-c]$ contains a monochromatic solution of $x+y+c=z$.
\end{lemma}

\begin{proof}
Let $\chi$ be an $r$-coloring of $[(c+1)M-c]$ and set $f(t)=(c+1)t-c$. The map $f$ is increasing with $f(1)=1$ and $f(M)=(c+1)M-c$, so $f$ maps $[M]$ into $[(c+1)M-c]$. The coloring $t\mapsto\chi(f(t))$ of $[M]$ has a monochromatic solution $u+v=w$. Then
$$
  f(u)+f(v)+c=(c+1)(u+v)-2c+c=(c+1)w-c=f(w),
$$
and $f(u)$, $f(v)$, $f(w)$ have the same color under $\chi$.
\end{proof}

Following the approach of Adhikari et al.~\cite[Corollary~4.10]{adhikari2016rado},
we use the following base coloring of $[13]$.
\begin{equation}\label{eq:base}
  D_1=\{1,4,10,13\},\qquad D_2=\{2,3,11,12\},\qquad D_3=\{5,6,7,8,9\}.
\end{equation}

\begin{lemma}\label{lem:base}
\begin{enumerate}
  \item[(a)] Every $3$-coloring of $[14]$ contains a monochromatic solution of $x+y=z$.
  \item[(b)] For each $s\in\{1,2,3\}$ there are no $u,v,w\in D_s$ with $u+v=w$ or $u+v+1=w$.
\end{enumerate}
\end{lemma}

\begin{proof}
Part (a) follows from the classical result $S(3)=13$, see \cite{landman_robertson2015}. For part (b) we list the sumsets:
\begin{align*}
  D_1+D_1&=\{2,5,8,11,14,17,20,23,26\},\\
  D_2+D_2&=\{4,5,6,13,14,15,22,23,24\},\\
  D_3+D_3&=\{10,11,\dots,18\}.
\end{align*}
For each $s$, neither $D_s+D_s$ nor $(D_s+D_s)+1$ meets $D_s$. For $s=1$ this is also clear from residues modulo $3$, since $D_1$ consists of integers congruent to $1$, while $D_1+D_1$ and $(D_1+D_1)+1$ consist of integers congruent to $2$ and $0$ modulo $3$ respectively.
\end{proof}

\begin{proposition}[Schaal \cite{Schaal}]\label{prop:diagonal}
For every integer $c\ge 0$ we have $T_3(c,c,c)=13c+14$.
\end{proposition}

\begin{proof}
\emph{Upper bound.} Lemma~\ref{lem:base}(a) and Lemma~\ref{lem:dilation} with $r=3$ and $M=14$ show that every $3$-coloring of $[14(c+1)-c]=[13c+14]$ contains a monochromatic solution of $x+y+c=z$. Hence $T_3(c,c,c)\le 13c+14$.

\emph{Lower bound.} Replace each entry of the coloring in \eqref{eq:base} by a block of $c+1$ consecutive integers of its color. Adding two entries and the shift can move the output block index one step past the sum of the input indices. This accounts for the second forbidden relation in Lemma~\ref{lem:base}(b). Put $L=c+1$. Write each $n\in[13L]$ uniquely as $n=(i-1)L+1+s$, where $i\in[13]$ is the block index and $0\le s<L$. Give $n$ the color of $i$ in \eqref{eq:base}. If $x$ and $y$ have block indices $i,j$ and offsets $s,s'$, then
$$
 x+y+c=(i+j-1)L+1+(s+s').
$$
Thus, whenever $z=x+y+c$ lies in $[13L]$, its block index is $t=i+j+\lfloor(s+s')/L\rfloor$. Since $0\le s+s'\le 2L-2$, either $t=i+j$ or $t=i+j+1$. If the solution were monochromatic, then $i$, $j$, $t$ would lie in the same class in \eqref{eq:base}, contradicting Lemma~\ref{lem:base}(b). So $[13c+13]$ has a $3$-coloring with no monochromatic solution of $x+y+c=z$, and $T_3(c,c,c)\ge 13c+14$.
\end{proof}

\begin{proof}[Proof of Theorem~\ref{thm:A}]
If the shifts are not all equal, the result follows
from Proposition~\ref{prop:unequal}. For a common
nonnegative shift, the result follows from
Proposition~\ref{prop:diagonal}. For a common negative
shift, the stated formula follows from
\cite[Corollary~3.2]{thanatipanonda2020rado},
as observed after the statement of the theorem.
\end{proof}

\section{More colors}\label{sec:more}

For $r\ge 1$ and integers $c_1,\dots,c_r$, define
$T_r(c_1,\dots,c_r)$ as in Definition~\ref{def:T3},
with colorings into $\{1,\dots,r\}$ and the equation
$x+y+c_i=z$ assigned to color $i$.
The three-color construction of Proposition~\ref{prop:unequal}
extends immediately to every $r\ge 3$.

The diagonal bounds in the following corollary are
special cases of the general bounds of
Thanatipanonda~\cite[Theorems~2.1 and~3.1]
{thanatipanonda2020rado}. For completeness, we include
a short derivation.

\begin{corollary}\label{cor:rcolors}
Let $r\ge 3$ and $c_1,\dots,c_r\in\Z$. Then
$T_r(c_1,\dots,c_r)$ is finite if and only if
$c_1=\cdots=c_r$. Moreover, for a common shift $c$, we have
$$
  T_r(c,\dots,c)\le
  \begin{cases}
    (c+1)S(r)+1, & c\ge 0,\\[4pt]
    \displaystyle
    \left\lfloor\frac{-cS(r)}{S(r)+1}\right\rfloor+1,
    & c<0.
  \end{cases}
$$
\end{corollary}

\begin{proof}
Suppose first that all shifts equal $c$, and put $s=S(r)$.
By the definition of $S(r)$, every $r$-coloring of $[s+1]$
contains a monochromatic solution of $x+y=z$.
For $c\ge 0$, Lemma~\ref{lem:dilation} with $M=s+1$ gives
$$
  T_r(c,\dots,c)\le (c+1)(s+1)-c=(c+1)s+1.
$$

For $c<0$, put $m=-c$ and
$$
  N=\left\lceil\frac{ms+1}{s+1}\right\rceil
   =\left\lfloor\frac{ms}{s+1}\right\rfloor+1.
$$
Since $m\ge 1$, we have $N\le m$. If $N=m$, the constant
triple $(m,m,m)$ is a monochromatic solution.
Otherwise, $N<m$. Consider the involution
$f\colon[N]\to[N]$ defined by $f(t)=N+1-t$. Then
$$
  x+y-m=z
  \quad\Longleftrightarrow\quad
  f(x)+f(y)+(m-N-1)=f(z).
$$
Put $d=m-N-1\ge 0$. By the choice of $N$,
$$
  N(s+1)\ge ms+1,
  \qquad\text{so}\qquad
  N\ge (m-N)s+1=(d+1)s+1.
$$
Let $\chi$ be an arbitrary $r$-coloring of $[N]$.
By the nonnegative case, the coloring
$t\mapsto\chi(f(t))$ admits a monochromatic solution
of $x+y+d=z$. Applying $f$ to this solution yields
a monochromatic solution of $x+y-m=z$ under $\chi$,
which proves the desired bound.

Now suppose that the shifts are not all equal.
Choose distinct indices $i,j,k\in\{1,\dots,r\}$
such that $c_i\ne c_j$. By Proposition~\ref{prop:unequal},
there exists a coloring of $\Z_{>0}$ with colors $i,j,k$
that avoids $(c_i,c_j,c_k)$.
Since an $r$-coloring need not use every color, this is
also an avoiding coloring for $(c_1,\dots,c_r)$.
Restricting it to $[N]$ for every positive integer $N$
gives $T_r(c_1,\dots,c_r)=\infty$.
\end{proof}

\begin{remark}\label{rem:rcolors}
For $r=3$, both bounds in Corollary~\ref{cor:rcolors}
are sharp by Theorem~\ref{thm:A}.
For $r\ge 4$, we do not determine the exact diagonal
values in general. The hypothesis $r\ge 3$ in the
finiteness criterion is essential, since distinct shifts
can give a finite two-color off-diagonal Rado
number~\cite{ABCN}.
\end{remark}

\section*{Part II. Two shifted Schur equations
with a shared variable}

Throughout Part II, the colors are red and blue, and $c$, $k$ are integers with $-1\le c\le k$. The systems $\Sa$ and $\Sb$ are those of \eqref{eq:S1} and \eqref{eq:S2}.

\section{Opposite parity and lower bounds}\label{sec:lowerB}

\begin{lemma}\label{lem:parity}
If $c\not\equiv k\pmod 2$, then $R_2(\Sa)=R_2(\Sb)=\infty$.
\end{lemma}

\begin{proof}
Color each positive integer red if it is odd and blue if it is even. In a monochromatic solution of $\Sa$ all five variables have a common parity $p$. Reducing $x_1+x_2+c=z$ modulo $2$ gives $c\equiv p-2p\equiv p$, and reducing $y_1+y_2+k=z$ gives $k\equiv p$. Hence $c\equiv k\pmod 2$. The same computation applied to $x_1+z+c=x_0$ and $y_1+z+k=y_0$ gives $c\equiv p\equiv k$ for a monochromatic solution of $\Sb$. So under the hypothesis, the coloring of $\Z_{>0}$ has no monochromatic solution of either system. Its restriction to $[N]$ has none either, for every $N$.
\end{proof}

\begin{lemma}\label{lem:BLcoloring}
Let $k\ge 0$. The coloring of $[4k+4]$ with the red set
$$
  [1,k+1]\cup[3k+4,4k+4]
$$
and the blue set $[k+2,3k+3]$ has no monochromatic solution of $u+v+k=w$.
\end{lemma}

\begin{proof}
If $u$ and $v$ are blue, then $u+v+k\ge 2(k+2)+k=3k+4$, so $w$ is red whenever $w\le 4k+4$. If $u$ and $v$ are red and both lie in $[1,k+1]$, then $k+2\le u+v+k\le 3k+2$, so $w$ is blue. If $u$ and $v$ are red and one of them lies in $[3k+4,4k+4]$, then $u+v+k\ge 1+(3k+4)+k=4k+5$, so $w$ lies outside $[4k+4]$.
\end{proof}

\begin{proposition}\label{prop:lowerB}
We have $R_2(\Sa)\ge 4k+5$ and $R_2(\Sb)\ge 4k+5$.
\end{proposition}

\begin{proof}
For $k=-1$, the lower bound is $4k+5=1$, which is immediate.
Now let $k\ge 0$ and use the coloring of $[4k+4]$ from
Lemma~\ref{lem:BLcoloring}. A monochromatic solution of $\Sa$ or $\Sb$
would yield a monochromatic solution of $u+v+k=w$ via
$(y_1,y_2,z)$ or $(y_1,z,y_0)$, respectively, contradicting the lemma.
Thus this coloring avoids monochromatic solutions of both systems, and
$$
R_2(\Sa)\ge 4k+5
\qquad\text{and}\qquad
R_2(\Sb)\ge 4k+5.
$$
\end{proof}
\section{An affine normalization}\label{sec:normalB}

From now on, assume $c\equiv k\pmod 2$, and put
$$
  \gamma=c+1,\qquad \delta=\frac{k-c}{2}.
$$
Then $\gamma$ and $\delta$ are nonnegative integers, $k=c+2\delta$, and
\begin{equation}\label{eq:endpoint}
  (4k+5)+c=8\delta+5\gamma .
\end{equation}
Consider the normalized systems
\begin{align}
  \Sa' &:\qquad X_1+X_2=Z,\qquad Y_1+Y_2+2\delta=Z, \label{eq:S1n}\\
  \Sb' &:\qquad X_1+Z=X_0,\qquad Y_1+Z+2\delta=Y_0, \label{eq:S2n}
\end{align}
to be solved in the interval $I=[\gamma,8\delta+5\gamma]$.

\begin{lemma}\label{lem:reduction}
If every red-blue coloring of $I$ contains a monochromatic solution of $\Sa'$, then $R_2(\Sa)\le 4k+5$. The same holds with $\Sa'$ and $\Sa$ replaced by $\Sb'$ and $\Sb$.
\end{lemma}

\begin{proof}
By \eqref{eq:endpoint}, $I=[c+1,(4k+5)+c]$, so $U\mapsto U-c$ is a bijection from $I$ onto $[4k+5]$. Given a red-blue coloring $\chi$ of $[4k+5]$, color each $U\in I$ by $\chi(U-c)$. By hypothesis there is a monochromatic solution $(X_1,X_2,Y_1,Y_2,Z)$ of $\Sa'$ in $I$. Put $x_i=X_i-c$, $y_i=Y_i-c$ and $z=Z-c$. These lie in $[4k+5]$ and have the same color under $\chi$. Moreover
$$
  x_1+x_2+c=X_1+X_2-c=Z-c=z
$$
and, using $k=c+2\delta$,
$$
  y_1+y_2+k=Y_1+Y_2+2\delta-c=Z-c=z .
$$
So $\chi$ has a monochromatic solution of $\Sa$. For $\Sb$ the same substitution turns a monochromatic solution $(X_1,X_0,Y_1,Y_0,Z)$ of $\Sb'$ into one of $\Sb$, because $x_1+z+c=X_1+Z-c=X_0-c=x_0$ and $y_1+z+k=Y_1+Z+2\delta-c=Y_0-c=y_0$.
\end{proof}
For integers $0\le a\le 8$ and $1\le b\le 5$, define
$$
  P_{ab}=a\delta+b\gamma.
$$
Since $\gamma,\delta\ge 0$, we have
$P_{01}=\gamma\le P_{ab}\le 8\delta+5\gamma=P_{85}$,
so every $P_{ab}$ lies in $I$.

We call $(a,b)$ a \emph{label}, write it as $\lb{ab}$, and associate it
with the point $P_{ab}$. A red-blue coloring $\chi$ of $I$ induces a
coloring of the labels by assigning $\lb{ab}$ the color $\chi(P_{ab})$.
Distinct labels can represent the same point, in which case they receive
the same color. The forcing arguments below apply to arbitrary red-blue
colorings of the labels and therefore apply to every coloring induced
by $\chi$.
\section{Two forcing certificates}\label{sec:certificates}

Consider a $5$-tuple of labels
$$
  (\lb{a_1b_1},\lb{a_2b_2},\lb{a_3b_3},\lb{a_4b_4},\lb{a_5b_5}).
$$
It is \emph{admissible for} $\Sa'$, in the order $(X_1,X_2,Y_1,Y_2,Z)$, if
\begin{equation}\label{eq:adm1}
  a_1+a_2=a_5,\qquad b_1+b_2=b_5,\qquad a_3+a_4+2=a_5,\qquad b_3+b_4=b_5 .
\end{equation}
In that case $P_{a_1b_1}+P_{a_2b_2}=(a_1+a_2)\delta+(b_1+b_2)\gamma=P_{a_5b_5}$ and $P_{a_3b_3}+P_{a_4b_4}+2\delta=(a_3+a_4+2)\delta+(b_3+b_4)\gamma=P_{a_5b_5}$, so the corresponding points form a solution of $\Sa'$ in $I$. Similarly, a $5$-tuple of labels is \emph{admissible for} $\Sb'$, in the order $(Z,X_1,X_0,Y_1,Y_0)$, if
\begin{equation}\label{eq:adm2}
  a_2+a_1=a_3,\qquad b_2+b_1=b_3,\qquad a_4+a_1+2=a_5,\qquad b_4+b_1=b_5,
\end{equation}
and then the corresponding points form a solution of $\Sb'$ in $I$. The admissibility of every tuple in the tables below can be read off from its digits.

Fix a red-blue coloring $\chi$ of $I$ and give each label $\lb{ab}$ the color $\chi(P_{ab})$. Suppose that the system under consideration does not have a monochromatic solution in $I$. Then no admissible tuple has all its labels in one color. This yields the following \emph{forcing rule}: if all distinct labels of an admissible tuple other than $\lb{ab}$ have the same color, then $\lb{ab}$ has the other color. Each table lists forced labels in order, each with the admissible tuple that forces it. The last row exhibits a monochromatic admissible tuple. For example, the first row of Case~1 for $\Sa'$ uses
$$
  P_{01}+P_{21}=P_{22}=P_{01}+P_{01}+2\delta.
$$
If $\lb{01}$ and $\lb{21}$ are red, then a red $\lb{22}$ would complete both equations with the same red sum. Thus $\lb{22}$ is blue. The same rule applies when the forced label occurs in several columns: assigning it one color assigns that color to every occurrence.

\begin{lemma}\label{lem:cert1}
Let $\gamma,\delta\ge 0$ be integers. Every red-blue coloring of $[\gamma,8\delta+5\gamma]$ contains a monochromatic solution of $\Sa'$.
\end{lemma}

\begin{proof}
Assume there is no monochromatic solution. The argument below uses only the colors of the $45$ labels and the admissibility of the listed tuples. It never uses that distinct labels represent distinct integers, so collisions between labels do not affect it. Interchanging the colors if necessary, we may assume that $\lb{01}$ is red. We branch on $\lb{21}$. If $\lb{21}$ is blue we branch on $\lb{11}$. When $\lb{11}$ is red we branch on $\lb{42}$, and when $\lb{11}$ is blue we branch on $\lb{62}$ and, if $\lb{62}$ is red, also on $\lb{84}$. This gives the six cases below, which exhaust all possibilities.

\medskip\noindent\begin{minipage}{\linewidth}\textit{Case 1.} $\lb{21}$ red.

\begin{center}\small
\begin{tabular}{@{}ll@{\qquad}ccccc@{}}
\toprule
Label & color & $X_1$ & $X_2$ & $Y_1$ & $Y_2$ & $Z$ \\
\midrule
$\lb{22}$ & blue & $\lb{01}$ & $\lb{21}$ & $\lb{01}$ & $\lb{01}$ & $\lb{22}$ \\
$\lb{42}$ & blue & $\lb{21}$ & $\lb{21}$ & $\lb{01}$ & $\lb{21}$ & $\lb{42}$ \\
$\lb{84}$ & red & $\lb{42}$ & $\lb{42}$ & $\lb{22}$ & $\lb{42}$ & $\lb{84}$ \\
$\lb{64}$ & red & $\lb{22}$ & $\lb{42}$ & $\lb{22}$ & $\lb{22}$ & $\lb{64}$ \\
$\lb{85}$ & blue & $\lb{01}$ & $\lb{84}$ & $\lb{01}$ & $\lb{64}$ & $\lb{85}$ \\
$\lb{43}$ & red & $\lb{42}$ & $\lb{43}$ & $\lb{22}$ & $\lb{43}$ & $\lb{85}$ \\
\midrule
\multicolumn{2}{@{}l}{all red} & $\lb{21}$ & $\lb{43}$ & $\lb{01}$ & $\lb{43}$ & $\lb{64}$ \\
\bottomrule
\end{tabular}
\end{center}
\end{minipage}

\medskip\noindent\begin{minipage}{\linewidth}\textit{Case 2.} $\lb{21}$ blue, $\lb{11}$ red, $\lb{42}$ red.

\begin{center}\small
\begin{tabular}{@{}ll@{\qquad}ccccc@{}}
\toprule
Label & color & $X_1$ & $X_2$ & $Y_1$ & $Y_2$ & $Z$ \\
\midrule
$\lb{22}$ & blue & $\lb{11}$ & $\lb{11}$ & $\lb{01}$ & $\lb{01}$ & $\lb{22}$ \\
$\lb{31}$ & blue & $\lb{11}$ & $\lb{31}$ & $\lb{11}$ & $\lb{11}$ & $\lb{42}$ \\
$\lb{62}$ & red & $\lb{31}$ & $\lb{31}$ & $\lb{21}$ & $\lb{21}$ & $\lb{62}$ \\
$\lb{63}$ & blue & $\lb{01}$ & $\lb{62}$ & $\lb{01}$ & $\lb{42}$ & $\lb{63}$ \\
$\lb{41}$ & red & $\lb{22}$ & $\lb{41}$ & $\lb{21}$ & $\lb{22}$ & $\lb{63}$ \\
\midrule
\multicolumn{2}{@{}l}{all red} & $\lb{01}$ & $\lb{41}$ & $\lb{11}$ & $\lb{11}$ & $\lb{42}$ \\
\bottomrule
\end{tabular}
\end{center}
\end{minipage}

\medskip\noindent\begin{minipage}{\linewidth}\textit{Case 3.} $\lb{21}$ blue, $\lb{11}$ red, $\lb{42}$ blue.

\begin{center}\small
\begin{tabular}{@{}ll@{\qquad}ccccc@{}}
\toprule
Label & color & $X_1$ & $X_2$ & $Y_1$ & $Y_2$ & $Z$ \\
\midrule
$\lb{22}$ & blue & $\lb{11}$ & $\lb{11}$ & $\lb{01}$ & $\lb{01}$ & $\lb{22}$ \\
$\lb{84}$ & red & $\lb{42}$ & $\lb{42}$ & $\lb{22}$ & $\lb{42}$ & $\lb{84}$ \\
$\lb{64}$ & red & $\lb{22}$ & $\lb{42}$ & $\lb{22}$ & $\lb{22}$ & $\lb{64}$ \\
$\lb{63}$ & red & $\lb{21}$ & $\lb{42}$ & $\lb{21}$ & $\lb{22}$ & $\lb{63}$ \\
$\lb{43}$ & blue & $\lb{01}$ & $\lb{63}$ & $\lb{01}$ & $\lb{43}$ & $\lb{64}$ \\
$\lb{85}$ & blue & $\lb{01}$ & $\lb{84}$ & $\lb{01}$ & $\lb{64}$ & $\lb{85}$ \\
\midrule
\multicolumn{2}{@{}l}{all blue} & $\lb{42}$ & $\lb{43}$ & $\lb{22}$ & $\lb{43}$ & $\lb{85}$ \\
\bottomrule
\end{tabular}
\end{center}
\end{minipage}

\medskip\noindent\begin{minipage}{\linewidth}\textit{Case 4.} $\lb{21}$ blue, $\lb{11}$ blue, $\lb{62}$ red, $\lb{84}$ red.

\begin{center}\small
\begin{tabular}{@{}ll@{\qquad}ccccc@{}}
\toprule
Label & color & $X_1$ & $X_2$ & $Y_1$ & $Y_2$ & $Z$ \\
\midrule
$\lb{42}$ & red & $\lb{21}$ & $\lb{21}$ & $\lb{11}$ & $\lb{11}$ & $\lb{42}$ \\
$\lb{63}$ & blue & $\lb{01}$ & $\lb{62}$ & $\lb{01}$ & $\lb{42}$ & $\lb{63}$ \\
$\lb{22}$ & blue & $\lb{42}$ & $\lb{42}$ & $\lb{22}$ & $\lb{42}$ & $\lb{84}$ \\
$\lb{32}$ & blue & $\lb{42}$ & $\lb{42}$ & $\lb{32}$ & $\lb{32}$ & $\lb{84}$ \\
$\lb{41}$ & red & $\lb{22}$ & $\lb{41}$ & $\lb{21}$ & $\lb{22}$ & $\lb{63}$ \\
$\lb{31}$ & red & $\lb{31}$ & $\lb{32}$ & $\lb{11}$ & $\lb{32}$ & $\lb{63}$ \\
\midrule
\multicolumn{2}{@{}l}{all red} & $\lb{31}$ & $\lb{31}$ & $\lb{01}$ & $\lb{41}$ & $\lb{62}$ \\
\bottomrule
\end{tabular}
\end{center}
\end{minipage}

\medskip\noindent\begin{minipage}{\linewidth}\textit{Case 5.} $\lb{21}$ blue, $\lb{11}$ blue, $\lb{62}$ red, $\lb{84}$ blue.

\begin{center}\small
\begin{tabular}{@{}ll@{\qquad}ccccc@{}}
\toprule
Label & color & $X_1$ & $X_2$ & $Y_1$ & $Y_2$ & $Z$ \\
\midrule
$\lb{42}$ & red & $\lb{21}$ & $\lb{21}$ & $\lb{11}$ & $\lb{11}$ & $\lb{42}$ \\
$\lb{63}$ & blue & $\lb{01}$ & $\lb{62}$ & $\lb{01}$ & $\lb{42}$ & $\lb{63}$ \\
$\lb{32}$ & red & $\lb{21}$ & $\lb{63}$ & $\lb{32}$ & $\lb{32}$ & $\lb{84}$ \\
$\lb{43}$ & red & $\lb{21}$ & $\lb{63}$ & $\lb{21}$ & $\lb{43}$ & $\lb{84}$ \\
$\lb{64}$ & blue & $\lb{32}$ & $\lb{32}$ & $\lb{01}$ & $\lb{43}$ & $\lb{64}$ \\
$\lb{22}$ & blue & $\lb{01}$ & $\lb{42}$ & $\lb{01}$ & $\lb{22}$ & $\lb{43}$ \\
$\lb{53}$ & red & $\lb{11}$ & $\lb{53}$ & $\lb{22}$ & $\lb{22}$ & $\lb{64}$ \\
$\lb{52}$ & blue & $\lb{01}$ & $\lb{52}$ & $\lb{01}$ & $\lb{32}$ & $\lb{53}$ \\
\midrule
\multicolumn{2}{@{}l}{all blue} & $\lb{11}$ & $\lb{52}$ & $\lb{21}$ & $\lb{22}$ & $\lb{63}$ \\
\bottomrule
\end{tabular}
\end{center}
\end{minipage}

\medskip\noindent\begin{minipage}{\linewidth}\textit{Case 6.} $\lb{21}$ blue, $\lb{11}$ blue, $\lb{62}$ blue.

\begin{center}\small
\begin{tabular}{@{}ll@{\qquad}ccccc@{}}
\toprule
Label & color & $X_1$ & $X_2$ & $Y_1$ & $Y_2$ & $Z$ \\
\midrule
$\lb{31}$ & red & $\lb{31}$ & $\lb{31}$ & $\lb{21}$ & $\lb{21}$ & $\lb{62}$ \\
$\lb{51}$ & red & $\lb{11}$ & $\lb{51}$ & $\lb{21}$ & $\lb{21}$ & $\lb{62}$ \\
$\lb{52}$ & blue & $\lb{01}$ & $\lb{51}$ & $\lb{01}$ & $\lb{31}$ & $\lb{52}$ \\
$\lb{83}$ & red & $\lb{21}$ & $\lb{62}$ & $\lb{11}$ & $\lb{52}$ & $\lb{83}$ \\
$\lb{32}$ & blue & $\lb{32}$ & $\lb{51}$ & $\lb{31}$ & $\lb{32}$ & $\lb{83}$ \\
$\lb{84}$ & red & $\lb{32}$ & $\lb{52}$ & $\lb{32}$ & $\lb{32}$ & $\lb{84}$ \\
$\lb{63}$ & blue & $\lb{01}$ & $\lb{83}$ & $\lb{01}$ & $\lb{63}$ & $\lb{84}$ \\
\midrule
\multicolumn{2}{@{}l}{all blue} & $\lb{11}$ & $\lb{52}$ & $\lb{11}$ & $\lb{32}$ & $\lb{63}$ \\
\bottomrule
\end{tabular}
\end{center}
\end{minipage}

Every case ends in a contradiction, which proves the lemma.
\end{proof}

\begin{lemma}\label{lem:cert2}
Let $\gamma,\delta\ge 0$ be integers. Every red-blue coloring of $[\gamma,8\delta+5\gamma]$ contains a monochromatic solution of $\Sb'$.
\end{lemma}

\begin{proof}
Assume there is no monochromatic solution. As in the proof of Lemma~\ref{lem:cert1}, only the colors of the labels and the admissibility of the listed tuples are used. We may assume that $\lb{01}$ is red. We branch on $\lb{22}$. If $\lb{22}$ is red we branch on $\lb{11}$. If $\lb{22}$ is blue we branch on $\lb{42}$, and if $\lb{42}$ is red we branch on $\lb{63}$ and, when $\lb{63}$ is blue, also on $\lb{11}$. This gives the six exhaustive cases below.

\medskip\noindent\begin{minipage}{\linewidth}\textit{Case 1.} $\lb{22}$ red, $\lb{11}$ red.

\begin{center}\small
\begin{tabular}{@{}ll@{\qquad}ccccc@{}}
\toprule
Label & color & $Z$ & $X_1$ & $X_0$ & $Y_1$ & $Y_0$ \\
\midrule
$\lb{21}$ & blue & $\lb{01}$ & $\lb{21}$ & $\lb{22}$ & $\lb{01}$ & $\lb{22}$ \\
$\lb{23}$ & blue & $\lb{01}$ & $\lb{22}$ & $\lb{23}$ & $\lb{01}$ & $\lb{22}$ \\
$\lb{02}$ & blue & $\lb{01}$ & $\lb{01}$ & $\lb{02}$ & $\lb{01}$ & $\lb{22}$ \\
$\lb{62}$ & red & $\lb{21}$ & $\lb{02}$ & $\lb{23}$ & $\lb{21}$ & $\lb{62}$ \\
$\lb{45}$ & red & $\lb{02}$ & $\lb{21}$ & $\lb{23}$ & $\lb{23}$ & $\lb{45}$ \\
$\lb{44}$ & blue & $\lb{01}$ & $\lb{44}$ & $\lb{45}$ & $\lb{01}$ & $\lb{22}$ \\
$\lb{03}$ & red & $\lb{21}$ & $\lb{23}$ & $\lb{44}$ & $\lb{03}$ & $\lb{44}$ \\
$\lb{04}$ & blue & $\lb{01}$ & $\lb{03}$ & $\lb{04}$ & $\lb{01}$ & $\lb{22}$ \\
$\lb{31}$ & blue & $\lb{31}$ & $\lb{31}$ & $\lb{62}$ & $\lb{11}$ & $\lb{62}$ \\
$\lb{53}$ & blue & $\lb{11}$ & $\lb{11}$ & $\lb{22}$ & $\lb{22}$ & $\lb{53}$ \\
\midrule
\multicolumn{2}{@{}l}{all blue} & $\lb{02}$ & $\lb{02}$ & $\lb{04}$ & $\lb{31}$ & $\lb{53}$ \\
\bottomrule
\end{tabular}
\end{center}
\end{minipage}

\medskip\noindent\begin{minipage}{\linewidth}\textit{Case 2.} $\lb{22}$ red, $\lb{11}$ blue.

\begin{center}\small
\begin{tabular}{@{}ll@{\qquad}ccccc@{}}
\toprule
Label & color & $Z$ & $X_1$ & $X_0$ & $Y_1$ & $Y_0$ \\
\midrule
$\lb{21}$ & blue & $\lb{01}$ & $\lb{21}$ & $\lb{22}$ & $\lb{01}$ & $\lb{22}$ \\
$\lb{23}$ & blue & $\lb{01}$ & $\lb{22}$ & $\lb{23}$ & $\lb{01}$ & $\lb{22}$ \\
$\lb{02}$ & blue & $\lb{01}$ & $\lb{01}$ & $\lb{02}$ & $\lb{01}$ & $\lb{22}$ \\
$\lb{43}$ & red & $\lb{02}$ & $\lb{21}$ & $\lb{23}$ & $\lb{21}$ & $\lb{43}$ \\
$\lb{64}$ & red & $\lb{21}$ & $\lb{02}$ & $\lb{23}$ & $\lb{23}$ & $\lb{64}$ \\
$\lb{42}$ & blue & $\lb{22}$ & $\lb{42}$ & $\lb{64}$ & $\lb{22}$ & $\lb{64}$ \\
$\lb{31}$ & red & $\lb{11}$ & $\lb{31}$ & $\lb{42}$ & $\lb{11}$ & $\lb{42}$ \\
$\lb{53}$ & red & $\lb{11}$ & $\lb{42}$ & $\lb{53}$ & $\lb{11}$ & $\lb{42}$ \\
\midrule
\multicolumn{2}{@{}l}{all red} & $\lb{22}$ & $\lb{31}$ & $\lb{53}$ & $\lb{01}$ & $\lb{43}$ \\
\bottomrule
\end{tabular}
\end{center}
\end{minipage}

\medskip\noindent\begin{minipage}{\linewidth}\textit{Case 3.} $\lb{22}$ blue, $\lb{42}$ red, $\lb{63}$ red.

\begin{center}\small
\begin{tabular}{@{}ll@{\qquad}ccccc@{}}
\toprule
Label & color & $Z$ & $X_1$ & $X_0$ & $Y_1$ & $Y_0$ \\
\midrule
$\lb{21}$ & blue & $\lb{21}$ & $\lb{21}$ & $\lb{42}$ & $\lb{01}$ & $\lb{42}$ \\
$\lb{41}$ & blue & $\lb{01}$ & $\lb{41}$ & $\lb{42}$ & $\lb{42}$ & $\lb{63}$ \\
$\lb{62}$ & red & $\lb{21}$ & $\lb{41}$ & $\lb{62}$ & $\lb{21}$ & $\lb{62}$ \\
\midrule
\multicolumn{2}{@{}l}{all red} & $\lb{01}$ & $\lb{62}$ & $\lb{63}$ & $\lb{42}$ & $\lb{63}$ \\
\bottomrule
\end{tabular}
\end{center}
\end{minipage}

\medskip\noindent\begin{minipage}{\linewidth}\textit{Case 4.} $\lb{22}$ blue, $\lb{42}$ red, $\lb{63}$ blue, $\lb{11}$ red.

\begin{center}\small
\begin{tabular}{@{}ll@{\qquad}ccccc@{}}
\toprule
Label & color & $Z$ & $X_1$ & $X_0$ & $Y_1$ & $Y_0$ \\
\midrule
$\lb{21}$ & blue & $\lb{21}$ & $\lb{21}$ & $\lb{42}$ & $\lb{01}$ & $\lb{42}$ \\
$\lb{31}$ & blue & $\lb{11}$ & $\lb{31}$ & $\lb{42}$ & $\lb{11}$ & $\lb{42}$ \\
$\lb{53}$ & blue & $\lb{11}$ & $\lb{42}$ & $\lb{53}$ & $\lb{11}$ & $\lb{42}$ \\
\midrule
\multicolumn{2}{@{}l}{all blue} & $\lb{22}$ & $\lb{31}$ & $\lb{53}$ & $\lb{21}$ & $\lb{63}$ \\
\bottomrule
\end{tabular}
\end{center}
\end{minipage}

\medskip\noindent\begin{minipage}{\linewidth}\textit{Case 5.} $\lb{22}$ blue, $\lb{42}$ red, $\lb{63}$ blue, $\lb{11}$ blue.

\begin{center}\small
\begin{tabular}{@{}ll@{\qquad}ccccc@{}}
\toprule
Label & color & $Z$ & $X_1$ & $X_0$ & $Y_1$ & $Y_0$ \\
\midrule
$\lb{21}$ & blue & $\lb{21}$ & $\lb{21}$ & $\lb{42}$ & $\lb{01}$ & $\lb{42}$ \\
$\lb{41}$ & red & $\lb{22}$ & $\lb{41}$ & $\lb{63}$ & $\lb{21}$ & $\lb{63}$ \\
$\lb{44}$ & red & $\lb{22}$ & $\lb{22}$ & $\lb{44}$ & $\lb{21}$ & $\lb{63}$ \\
$\lb{62}$ & blue & $\lb{01}$ & $\lb{41}$ & $\lb{42}$ & $\lb{41}$ & $\lb{62}$ \\
$\lb{85}$ & red & $\lb{22}$ & $\lb{63}$ & $\lb{85}$ & $\lb{21}$ & $\lb{63}$ \\
$\lb{24}$ & blue & $\lb{41}$ & $\lb{44}$ & $\lb{85}$ & $\lb{24}$ & $\lb{85}$ \\
$\lb{02}$ & red & $\lb{02}$ & $\lb{22}$ & $\lb{24}$ & $\lb{02}$ & $\lb{24}$ \\
$\lb{03}$ & red & $\lb{21}$ & $\lb{03}$ & $\lb{24}$ & $\lb{21}$ & $\lb{62}$ \\
$\lb{31}$ & red & $\lb{31}$ & $\lb{31}$ & $\lb{62}$ & $\lb{11}$ & $\lb{62}$ \\
$\lb{53}$ & red & $\lb{11}$ & $\lb{11}$ & $\lb{22}$ & $\lb{22}$ & $\lb{53}$ \\
\midrule
\multicolumn{2}{@{}l}{all red} & $\lb{02}$ & $\lb{01}$ & $\lb{03}$ & $\lb{31}$ & $\lb{53}$ \\
\bottomrule
\end{tabular}
\end{center}
\end{minipage}

\medskip\noindent\begin{minipage}{\linewidth}\textit{Case 6.} $\lb{22}$ blue, $\lb{42}$ blue.

\begin{center}\small
\begin{tabular}{@{}ll@{\qquad}ccccc@{}}
\toprule
Label & color & $Z$ & $X_1$ & $X_0$ & $Y_1$ & $Y_0$ \\
\midrule
$\lb{84}$ & red & $\lb{42}$ & $\lb{42}$ & $\lb{84}$ & $\lb{22}$ & $\lb{84}$ \\
$\lb{64}$ & red & $\lb{22}$ & $\lb{42}$ & $\lb{64}$ & $\lb{22}$ & $\lb{64}$ \\
$\lb{63}$ & blue & $\lb{01}$ & $\lb{63}$ & $\lb{64}$ & $\lb{63}$ & $\lb{84}$ \\
$\lb{21}$ & red & $\lb{21}$ & $\lb{21}$ & $\lb{42}$ & $\lb{22}$ & $\lb{63}$ \\
$\lb{43}$ & blue & $\lb{43}$ & $\lb{21}$ & $\lb{64}$ & $\lb{01}$ & $\lb{64}$ \\
$\lb{85}$ & red & $\lb{43}$ & $\lb{42}$ & $\lb{85}$ & $\lb{22}$ & $\lb{85}$ \\
\midrule
\multicolumn{2}{@{}l}{all red} & $\lb{01}$ & $\lb{84}$ & $\lb{85}$ & $\lb{64}$ & $\lb{85}$ \\
\bottomrule
\end{tabular}
\end{center}
\end{minipage}

Every case ends in a contradiction, which proves the lemma.
\end{proof}

\begin{proof}[Proof of Theorem~\ref{thm:B}]
If $c\not\equiv k\pmod 2$, both numbers are infinite by Lemma~\ref{lem:parity}. If $c\equiv k\pmod 2$, Proposition~\ref{prop:lowerB} gives the lower bound $4k+5$. Lemmas~\ref{lem:cert1} and~\ref{lem:cert2}, applied with $\gamma=c+1$ and $\delta=(k-c)/2$, verify the hypotheses of Lemma~\ref{lem:reduction} for $\Sa'$ and $\Sb'$. This gives the upper bound $4k+5$ for both systems.
\end{proof}

\begin{remark}\label{rem:certB}
The two certificates were found by computer. Each label was treated as a Boolean variable, every admissible tuple contributed one clause forbidding the all-red assignment and one forbidding the all-blue assignment, and unit propagation with branching produced the case trees above. The resulting proofs do not depend on that search, since every branch, forced color and terminal tuple is listed explicitly. When $c=k$ we have $\delta=0$, and the upper bound also follows directly from the Burr--Loo theorem. A monochromatic solution $(u,v,w)$ of $u+v+k=w$ gives the solution $x_1=y_1=u$, $x_2=y_2=v$, $z=w$ of $\Sa$, and the solution $x_1=y_1=u$, $z=v$, $x_0=y_0=w$ of $\Sb$.
\end{remark}

\section*{Acknowlegments}
Saraswati Girish Nanoti is grateful to the
Anusandhan National Research Foundation (ANRF) for National Post-Doctoral Fellowship (N-PDF) grant no. SP/ANRF 25-0599.06, Govt. of India.

\section*{Declaration of generative AI use}

We used ChatGPT to generate and refine proofs,
improve the language, and organize the manuscript.
We have verified all proofs, reviewed the final
manuscript, and take full responsibility for its content.
\bibliographystyle{plain}
\bibliography{references}

@article{Schur,
  author = {Schur, Issai},
  title = {{\"U}ber die {K}ongruenz $x^m + y^m \equiv z^m \pmod p$},
  volume = {25},
  journal = {Jahresbericht der Deutschen
Mathematikervereinigung },
  pages = {114--117},
  year = {1916}
}

@article{BurrLoo1975,
  author = {Burr, Stefan A. and Loo, S. J.},
  title = {On the {R}ado numbers of some linear equations},
  journal = {Preprint},
  year = {1975}
}

@book{landman_robertson2015,
  author    = {Landman, Bruce M. and Robertson, Aaron},
  title     = {Ramsey Theory on the Integers},
  publisher = {American Mathematical Society},
  series    = {Student Mathematical Library},
  volume    = {73},
  edition   = {Second},
  year      = {2015}
}

@inproceedings{heule2018schur,
  author    = {Heule, Marijn J. H.},
  title     = {{Schur} Number Five},
  booktitle = {Proceedings of the Thirty-Second AAAI Conference
               on Artificial Intelligence},
  publisher = {AAAI Press},
  year      = {2018},
  pages     = {6598--6606},
  doi       = {10.1609/aaai.v32i1.12209}
}

@article{johnson2005disjunctive,
  title={Disjunctive {Rado} numbers},
  author={Johnson, Brenda and Schaal, Daniel},
  journal={Journal of Combinatorial Theory, Series A},
  volume={112},
  number={2},
  pages={263--276},
  year={2005},
  publisher={Elsevier}
}

@article{sabo2007disjunctive,
  title={Disjunctive {Rado} numbers for $x_1+ x_2+ c= x_3$},
  author={Sabo, Dusty and Schaal, Daniel and Tokaz, Jacent},
  journal={Integers},
  volume={7},
  pages={A29},
  year={2007}
}

@article{vestal2025linear,
  volume={236}, pages={103--113}, doi={10.61091/cn236-07},
  title={A linear system involving the equation $x_1+ x_2+ c= x_0$},
  author = {Vestal, Jr., Donald L. and Glackin, Anthony},
  journal={Congressus Numerantium},
  year={2025}
}

@article{adak2027off,
  title={Off-diagonal {Rado} number for $x+y+c=z$ and $x+qy=z$},
  author={Adak, Rajat and Bakshi, Yash and Chandran, L. Sunil and Nanoti, Saraswati Girish},
  journal={Discrete Applied Mathematics},
  volume={398},
  pages={6--13},
  year={2027},
  publisher={Elsevier}
}

@article{ABCN,
  author  = {Adak, Rajat and Bakshi, Yash and Chandran, L. Sunil
             and Nanoti, Saraswati Girish},
  title   = {Off-diagonal {Rado} numbers for $x+y+c=z$
             and $x+y+k=z$},
  journal = {Integers},
  volume  = {26},
  year    = {2026},
  pages   = {A127},
  url     = {https://math.colgate.edu/~integers/aa127/aa127.pdf}
}

@inproceedings{ahmed2025symbolic,
  author    = {Ahmed, Tanbir and Zaman, Lamina and Bright, Curtis},
  title     = {Symbolic Sets for Proving Bounds on {Rado} Numbers},
  booktitle = {Proceedings of the 10th International Workshop on
               Satisfiability Checking and Symbolic Computation},
  series    = {CEUR Workshop Proceedings},
  volume    = {4116},
  pages     = {55--75},
  publisher = {CEUR-WS.org},
  year      = {2025},
  url       = {https://ceur-ws.org/Vol-4116/paper139.pdf}
}

@article{Schaal,
  author={Schaal, Daniel}, title={A family of 3-color {Rado} numbers},
  journal={Congressus Numerantium}, volume={111}, year={1995}, pages={150--160}
}

@article{thanatipanonda2020rado,
  author  = {Thanatipanonda, Thotsaporn},
  title   = {{Rado} numbers of regular nonhomogeneous equations},
  journal = {Discrete Mathematics Letters},
  volume  = {4},
  year    = {2020},
  pages   = {5--10},
  url     = {https://www.dmlett.com/archive/v4/DML20_v4_p5_10.pdf}
}

@article{adhikari2016rado,
  author  = {Adhikari, S. D. and Boza, L. and
             Eliahou, S. and Mar{\'i}n, J. M. and
             Revuelta, M. P. and Sanz, M. I.},
  title   = {On the {$n$}-color {Rado} number for the
             equation {$x_1+x_2+\cdots+x_k+c=x_{k+1}$}},
  journal = {Mathematics of Computation},
  volume  = {85},
  number  = {300},
  pages   = {2047--2064},
  year    = {2016},
  doi     = {10.1090/mcom/3034}
}
\end{document}